\documentclass{amsart}
\usepackage{geometry, graphicx, layout, multicol, tikz, textcomp, wrapfig, float, xfrac, faktor, nicefrac, setspace, amsthm, epstopdf, xcolor, multirow, amssymb, amsmath, tensor, mathrsfs}
\usepackage[utf8]{inputenc}
\usepackage[english]{babel}
\usepackage[utf8]{inputenc}
\usepackage[english]{babel}
\RequirePackage{fix-cm}
\usepackage[fontsize=12pt]{fontsize}
\usepackage[pagewise]{lineno}
\theoremstyle{plain}
\usepackage{enumerate,bm}

\title[A Fixed Character Degree]{Groups with a Fixed Character Degree Equaling the Order of an Extraspecial Sylow Subgroup}
\author{Mark L. Lewis \and Brandon Martin}
\address{Department of Mathematical Sciences, Kent State University, Kent, OH 44242}
\email{lewis@math.kent.edu}
\email{bmarti52@kent.edu}

\begin{document}
\onehalfspacing
\newtheorem{theorem}{Theorem}
\newtheorem*{ulemma}{Lemma}
\newtheorem*{utheorem}{Theorem}
\newtheorem*{theoremone}{Theorem 1}

\maketitle

\begin{abstract} Previously, we considered a finite solvable group having an abelian Hall $\pi$-subgroup whose order is an irreducible character degree, and obtained a sequence of congruences whose moduli multiply to that degree.  In this paper, we investigate the case when the Hall $\pi$-subgroup is nonabelian, with particular emphasis on extraspecial Sylow subgroups. We show that the desired sequence of congruences can still be obtained to a class of nonabelian Hall subgroups.
\end{abstract}

\section{Introduction} 
We will let all groups be finite and solvable throughout this paper.  Let $G$ be a group of order $d(d+e)$ where $e>1$ is an integer and $d\in\text{cd}(G)$, where $\text{cd}(G)=\{\chi(1)\text{ $|$ }\chi\in\text{Irr}(G)\}$.  N. Hung, Lewis, and Schaeffer Fry \cite{LHS} proved that if $d$ is the degree of a complex irreducible character of $G$ where $|G|=d(d+e)$ for some integer $e>1$, then $|G|\leq e^4-e^3$.  Their proof uses the classification of finite simple groups.  Also, by earlier work by Isaacs \cite{Is}, the bound of $e^4-e^3$ is the best possible. \par 

The above results assume that $d\in\text{cd}(G)$.  We now consider this problem from the opposite perspective, as suggested by the authors of \cite{LHS}.  In particular, we will no longer assume that $d\in\text{cd}(G)$, and we look to characterize conditions on $G$ which result in $d$ being an irreducible character degree of $G$. \par 
Later, as motivated by \cite{LHS}, many began to consider this problem from a different perspective.  When we no longer assume $d\in\text{cd}(G)$, is it possible to characterize conditions on $G$ which result in $d$, indeed, being an irreducible character degree of $G$, where $|G|=d(d+e)$?  First, Snyder \cite{Sny} classified all such groups with $e=2$ and $e=3$.  Following this, 
Durfee and Jensen \cite{DJ} classified all such groups with $4\leq e\leq 6$, as well as all irreducible character degrees, $d$, which can occur with $e=7$. Then, Sambale \cite{Sam} extended this classification of $d$ for all values when $e\leq 11$.  Much of the previous work has relied on computer algebra systems, with obvious limitations as $e$ gets larger.   \par
The results above concern determining when some fixed integer occurs as an irreducible character degree.  Motivated by these problems, we instead investigate the arithmetic structure forced by solvable groups admitting large irreducible character degrees.\par  Previously, in \cite{B1}, we considered the case when $(d,d+e)=1$ and $d$ is square-free.  We proved that the existence of the character degree $D=|G|_\pi$, where $\pi$ is the set of prime divisors of $|G|$, is equivalent to an explicit system of arithmetic congruences such that the product of the moduli is equal to our irreducible character degree, $D$.  Next, in \cite{B2}, we removed the assumption that $d$ is square free and were able to extend the result to the case when $A\in\text{Hall}_\pi(G)$ is abelian, where $\pi$ is the set of prime divisors of the character degree, $D$.  We now look to extend this result to cases in which $A$ is not abelian.  In general, if $A$ is a nonabelian Hall $\pi$-subgroup of $G$, the arithmetic conditions are not forced.  However, we are able to show in this paper that if $A$ is an extraspecial Sylow $\pi$-subgroup of order $d^{2m+1}$ where $m\in\mathbb{N}$, we obtain the desired result.  That is, 
\begin{utheorem}
Let $G$ be a finite solvable group such that $|G|=d^{2m+1}p_1^{a_1}\cdots p_n^{a_n}$ where $d,p_1,\dots, p_n$ are distinct primes and $m\in\mathbb{N}$.  Let $A\in\text{Syl}_d(G)$ of order \newline $D=d^{2m+1}\in\text{cd}(G)$.  Then, there exist an index $i$, $e_1,\dots,e_s\in\mathbb{N}$, and $b_1,\dots b_s\in\mathbb{N}$ such that $$p_i^{e_r}\equiv 1(\text{mod }d^{b_r}), \text{    } 1\leq r\leq s$$ where $\sum_{r=1}^sb_r=2m+1$ and $\sum_{r=1}^s e_r\leq a_i$. 
\end{utheorem}

\section{Background}
In \cite{B2} we consider the case when $A\in\text{Hall}_{\pi}(G)$ is abelian, where $\pi$ is the set of prime divisors of our fixed character degree, $D$.  We were able to obtain the desired congruences.  Let's discuss what we know if $A\in\text{Hall}_{\pi}(G)$ is nonabelian.  Note that for our main result below, we will only consider the case when $\pi$ has a single prime divisor, and so we will later take $A$ to be a Sylow $d$-subgroup of $G$.  \par 
Suppose $G$ is a solvable group where $D=d_1^{k_1}\cdots d_m^{k_m}\in\text{cd}(G)$. Let $A\in\text{Hall}_{\pi}(G)$ where $\pi$ is the set of prime divisors of $D$. Note that since $G$ is solvable, we know Hall subgroups exist.   Now, as we did in the case when $A$ was abelian \cite{B2}, we will define $P_i=O_{p_i}(G)$ and $V_i=P_i/\Phi(P_i)$, and we showed the action of $A$ on $V=\bigoplus_iV_i$ is faithful.  In \cite{B2}, we used the fact that $A$ was abelian to show that $O_{d_j}(G)=1$ for each $j$.  In general, we may fix $d_j\in\pi$ where $\pi$ is the set of prime divisors of the character degree $\chi(1)=D$, where $\chi\in\text{Irr}(G)$, and suppose $N=O_{d_j}(G)\neq 1$.  Since $N$ is a nontrivial normal $d_j$-subgroup of $G$, we can choose a minimal normal subgroup $M$ of $G$ contained in $N$.  Since $G$ is solvable, $M$ is an elementary abelian $d_j$-group.  Now, since $\chi(1)_{d_j}=|G|_{d_j}$, the character $\chi$ has $d_j$-defect zero.  But, a group with an irreducible character of $d_j$-defect zero has no nontrivial normal $d_j$-subgroup \cite{CTFG}, a contradiction.  Thus $O_{d_j}(G)=1$ for all $j$.  Now, by Mashke's theorem \cite{CTFG}, each $V_i$ decomposes into irreducible $\mathbb{F}_{p_i}A$-modules.  We then select irreducible summands $H_1,\dots, H_s$ successively such that $A_r=C_{A_{r-1}}(H_r)<A_{r-1}$. Since $A$ is finite, each centralizer is proper in the next, and the action on $V$ is faithful, this chain must eventually terminate at some $A_t=1$.  Now, every $C_A(H_r)\trianglelefteq A$, and so $A_r=A_{r-1}\cap C_A(H_r)\trianglelefteq A$.  The action of $A_{r-1}$ on $H_r$ gives a homomorphism $$\rho_r:A_{r-1}\rightarrow \text{GL}(e_r,p_i),$$ such that each kernel is $A_r$.  Thus, $$B_r=A_{r-1}/A_r\cong \rho_r(A_{r-1})\leq \text{GL}(e_r,p_i).$$ By Lagrange \cite{FGT}, $|B_r|\mid p_i^{e_r(e_r-1)/2}\prod_{k=1}^{e_r}(p_i^k-1)$, but since $B_r$ is a $\pi$-group and $p_i\notin \pi$, we have $$|B_r|\mid \prod_{k=1}^{e_r}(p_i^k-1),$$ where $\prod_r|B_r|=D$ and since the selected $H_r$ are distinct, we have that $$\sum_{r:i_r=i} e_r\leq \dim_{\mathbb{F}_{p_i}}V_i\leq a_i \text{  for each $i$}.$$ \par 
    Thus, when $A$ is nonabelian, we can still obtain a sequence of quotients whose orders multiply to $D$, with each $B_r$ embedding into $\text{GL}(e_r,p_i)$.  However, unlike in the case when $A$ is abelian, these quotients $B_r$ need not be cyclic, and so we cannot necessarily conclude that $p_i^{e_r}\equiv 1(\text{mod }|B_r|)$ for each $r$.  Instead, we obtain a weaker divisibility condition that $|B_r|\mid \prod_{k=1}^{e_r}(p_i^k-1)$.  However, we will show that when $A$ is extraspecial, we will be able to obtain congruences, as we did in \cite{B2}, such that the product of their moduli is equal to $D$ and still preserving the bounds on the exponents.

\section{Main Results}

We are now ready to prove our main result.  We will restate the result for convenience.

\begin{utheorem}
    Let $G$ be a finite solvable group such that $|G|=d^{2m+1}p_1^{a_1}\cdots p_n^{a_n}$ where $d,p_1,\dots, p_n$ are distinct primes and $m\in\mathbb{N}$.  Let $A\in\text{Syl}_d(G)$ of order \newline $D=d^{2m+1}\in\text{cd}(G)$.  Then, there exist an index $i$, $e_1,\dots,e_s\in\mathbb{N}$, and $b_1,\dots b_s\in\mathbb{N}$ such that $$p_i^{e_r}\equiv 1(\text{mod }d^{b_r}), \text{    } 1\leq r\leq s$$ where $\sum_{r=1}^sb_r=2m+1$ and $\sum_{r=1}^s e_r\leq a_i$. 
\end{utheorem}
\begin{proof}
Let $A\in\text{Syl}_d(G)$ be extraspecial.  Then, by assumption, $|A|=D=d^{2m+1}\in\text{cd}(G)$ for some $m\in\mathbb{N}$. Since $A$ is extraspecial, $Z(A)=A'=\Phi(A)$ with $|Z(A)|=d$.  Let $Z=Z(A)$.  Since $A$ acts faithfully on $V=\bigoplus_iV_1$, we know that $Z$ cannot act trivially on every irreducible summand $H_r$.  Thus, there exists some $i$ and some irreducible summand $H\leq V_i$ such that $Z\nleq C_A(H)$.  \par We claim $C_A(H)=1$.  Suppose not.  Let $N=C_A(H)$.  Since $H$ is an $A$-module, $N\trianglelefteq A$.  Every nontrivial normal subgroup of a finite $d$-group intersects its center nontrivially, and so if $N\neq 1$, then $N\cap Z\neq 1$.  But, $|Z|=d$ thus $Z\leq N$, a contradiction to the choice of $H$.  Hence $C_A(H)=1$ and so $H$ is a faithful irreducible $\mathbb{F}_{p_i}A$-module.  Note the guaranteed existence of such a faithful irreducible summand is our first difference in the case when $A$ is extraspecial versus when $A$ is a general nonabelian group.  \par
Let $p=p_i$ and let $f$ be the multiplicative order of $p$ modulo $d$.  That is, $p^f\equiv 1(\text{mod }d)$.  We know that an extraspecial group of order $d^{2m+1}$ has exactly $d^{2m}$ complex linear characters and $d-1$ nonlinear irreducible characters.   Every nonlinear irreducible character that has degree $d^m$ is faithful and determined by its nontrivial central character.  
Since $p\neq d$, Mashke's theorem \cite{CTFG} implies that extending scalars to the algebraic closure $\overline{\mathbb{F}_p}$ gives a completely reducible module $$\bar{H}= H\otimes_{\mathbb{F}_p} \bar{\mathbb{F}_p}.$$ Since $H$ is irreducible over $\mathbb{F}_p$, the irreducible constituents of $\bar{H}$ are pairwise non-isomorphic and form a single orbit under the Frobenius automorphism $\alpha\mapsto\alpha^p$.  Moreover, each constituent is faithful.  Indeed, the center $Z$ acts nontrivially on every constituent, and every nontrivial normal subgroup of $A$ contains $Z$, thus each constituent has dimension $d^m$.  Now, let $z$ generate $Z$.  By Schur's lemma \cite{CTFG}, $z$ acts on each irreducible constituent as a nontrivial $d^{\text{th}}$ root of unity.  Let $\gamma$ be such a root.  The Frobenius automorphism sends $\gamma$ to $\gamma^p$, and the least positive integer $f$ satisfying $\gamma^{p^f}=\gamma$ is the same $f$ as defined above.  Since the faithful irreducible representations of $A$ are uniquely determined by their central characters, the Frobenius orbit contains exacts $f$ constituents.  Hence $$\dim_{\mathbb{F}_p}H=d^mf.$$ \par
Now, since $H\leq V_i=P_i/\Phi(P_i)$, we have $\dim_{\mathbb{F}_{p_i}}H\leq \dim_{\mathbb{F}_{p_i}}V_i$ and \newline $|V_i|\leq |P_i|\leq p_i^{a_i}$. Thus $\dim_{\mathbb{F}_{p_i}}V_i\leq a_i$.  Hence $$d^mf\leq a_i.$$ \par We consider two cases: \par Case 1: $d$ is odd. \newline We have $p_i^{f_i}\equiv 1(\text{mod }d)$.  Let $e_r=f_i$ and $b_r=1$.  For every $1\leq r\leq s$, we have $$\underbrace{p_i^{f_i}\equiv 1(\text{mod }d),\dots,p_i^{f_i}\equiv 1(\text{mod }d)}_{2m+1 \text{ congruences}}.$$ The product of the moduli is $\prod_{r=1}^sd^{b_r}=d^{2m+1}=D$ and $\sum_{r=1}^{2m+1}e_r=(2m+1)f_i$.  Since $d\geq 3$ and $m\geq 1$, we have that $2m+1\leq d^m$.  Thus $$\sum_{r=1}^{2m+1}e_r\leq d^mf_i=\dim_{\mathbb{F}_{p_i}}H\leq a_i.$$ \par
Case 2: $d=2$. \newline We know that $p_i$ must be odd since $d\neq p_i$ for all $i$.  By the earlier result, we know $2^m\leq a_i$.  For every odd integer $p_i$, we have $$p_i^2\equiv 1(\text{mod }8), \underbrace{p_i\equiv 1(\text{mod }2),\dots,p_i\equiv 1(\text{mod }2)}_{2m-2 \text{ congruences}}.$$  For the smallest possible case, when $m=1$, we have the product of the moduli is $8\cdot2^{2m-2}=2^{2m+1}=D$ and the sum of the exponents of $p_i$ is $2+(2m-2)=2m$.  Since $2m\leq 2^m$ for all $m\geq 1$, we have $$\sum_re_r=2m\leq 2^m\leq a_i.$$

\end{proof}

\end{document}